\RequirePackage{iftex}
\ifpTeX
  \documentclass[12pt,dvipdfmx]{amsart}
\else
  \documentclass[12pt]{amsart}
\fi

\usepackage{amsmath}
\usepackage{mathtools}
\usepackage{amssymb}
\usepackage{amsthm}
\usepackage{amscd}
\usepackage{mathrsfs}
\IfFileExists{dsfont.sty}{\usepackage{dsfont}}{}
\IfFileExists{bbm.sty}{\usepackage{bbm}}{}

\usepackage{graphicx}

\usepackage[dvipsnames]{xcolor}
\usepackage[normalem]{ulem}
\usepackage{comment}

\usepackage{multirow}
\usepackage{bigdelim}
\usepackage{enumerate}
\usepackage{enumitem}
\usepackage[all]{xy}
\usepackage{tikz}

\usepackage[most]{tcolorbox}
\tcbuselibrary{breakable, skins, theorems}
\tcbset{
  mybox/.style={
    colback=white,
    colframe=green!35!black,
    fonttitle=\bfseries,
    breakable=true
  }
}

\PassOptionsToPackage{final}{showkeys}
\usepackage{showkeys} 

\setlist[enumerate]{label=$(\arabic*)$}

\usepackage[colorlinks,linkcolor=red,anchorcolor=blue,citecolor=blue]{hyperref}

\newtheorem{thm}{Theorem}[section]

\newtheorem{cor}[thm]{Corollary}
\newtheorem{prop}[thm]{Proposition}

\theoremstyle{definition}
\newtheorem{defn}[thm]{Definition}

\newtheorem{ex}[thm]{Example}

\theoremstyle{remark}

\numberwithin{equation}{section}

\newcommand{\codim}{\operatorname{codim}}

\newcommand{\SheafHom}[1]{\mathscr{H}\!\mathit{om}_{#1}}

\DeclareMathOperator{\Ric}{Ric}

\DeclareMathOperator{\tr}{tr}

\newcommand{\abs}[1]{\left\lvert#1\right\rvert}
 
\newcommand{\Rm}{\operatorname{Rm}}

\newcommand{\cE}{\mathcal{E}}
\newcommand{\cF}{\mathcal{F}}

\newcommand{\cH}{\mathcal{H}}

\newcommand{\cO}{\mathcal{O}}

\newcommand{\cT}{\mathcal{T}}

\newcommand{\cW}{\mathcal{W}}

\DeclareMathOperator{\id}{id}

\newcommand{\univ}{\mathrm{univ}}
\newcommand{\reg}{\mathrm{reg}}
\newcommand{\sing}{\mathrm{sing}}

\newcommand{\orb}{\mathrm{orb}}

\newcommand{\dbar}{\overline{\partial}}

\newcommand{\R}{\mathbb{R}}

\newcommand{\N}{\mathbb{N}}
\newcommand{\C}{\mathbb{C}}
\newcommand{\Q}{\mathbb{Q}}

\newcommand{\mP}{\mathbb{P}}

\newcommand{\underalign}[2]{\quad \underset{\mathclap{\strut #1}}{#2}\quad}

\makeatletter
\renewcommand{\tocsection}[3]{%
  \indentlabel{\@ifnotempty{#2}{\ignorespaces#1 #2.\quad}}#3%
}
\renewcommand{\tocsubsection}[3]{%
  \hspace{0.75em}\indentlabel{\@ifnotempty{#2}{\ignorespaces#1 #2.\quad}}#3%
}
\renewcommand{\tocsubsubsection}[3]{%
  \hspace{1.5em}\indentlabel{\@ifnotempty{#2}{\ignorespaces#1 #2.\quad}}#3%
}
\makeatother
\newcommand{\SheafEnd}{\mathscr{E}\!\mathit{nd}}
\newcommand{\PP}{\mP}
\newcommand{\OO}{\cO}
\newcommand{\BB}{\mathbb{B}}
\DeclareMathOperator{\ad}{ad}
\DeclareMathOperator{\PU}{PU}
\newcommand{\hc}{\widehat c}

\title[Bochner-flat K\"ahler metrics on klt varieties]{A Kamishima--Bryant uniformization theorem
for klt varieties with Bochner-flat K\"ahler metrics}
\author{Masataka IWAI}
\address{Department of Mathematics, Graduate School of Science, the University of Osaka,
1-1, Machikaneyama-cho, Toyonaka, Osaka 560-0043, Japan.}
\email{{\tt masataka@math.sci.osaka-u.ac.jp}}
\email{{\tt masataka.math@gmail.com}}
\hypersetup{pdftitle={A Kamishima\textendash{}Bryant uniformization theorem for klt varieties with Bochner-flat K\"ahler metrics},pdfauthor={Masataka IWAI}}
\date{\today}
\subjclass[2020]{Primary 32Q30, Secondary 32Q15, 14C30, 32S20}
\keywords{Bochner-flat K\"ahler metrics, uniformization, klt varieties, quasi-\'etale covers, constant scalar curvature}
\begin{document}
\emergencystretch=2em
\begin{abstract}
By the Kamishima--Bryant theorem, the universal cover of a compact Bochner-flat K\"ahler manifold is biholomorphic to $\C^n$, $\C \PP^n$, $\BB^n$, or $\C \PP^p\times\BB^q$.
In this paper, we extend this uniformization theorem to compact klt K\"ahler varieties:
For a compact klt K\"ahler variety $X$, if its regular locus $X_{\reg}$ admits a Bochner-flat K\"ahler metric of constant scalar curvature, then there exists a finite quasi-\'etale cover $\gamma\colon Y\to X$ such that $Y$ is smooth and the universal cover of $Y$ is biholomorphic to $\C^n$, $\C \PP^n$, $\BB^n$, or $\C \PP^p\times\BB^q$.
As a corollary, for a compact klt K\"ahler variety $X$, if its regular  locus $X_{\reg}$ admits a K\"ahler metric of constant holomorphic sectional curvature,
 then $X$ admits a finite quasi-\'etale cover by a smooth quotient of $\C^n$, $\C \PP^n$, or $\BB^n$.
\end{abstract}
\maketitle
\tableofcontents

\medskip

\section{Introduction}\label{sec:intro}
Our starting point is the equality case of the Miyaoka--Yau inequality.
Let $X$ be an $n$-dimensional connected compact K\"ahler manifold with $n \geq 2$.
By \cite[Theorem~2]{CO75}, every K\"ahler--Einstein metric $\omega$ on $X$ satisfies the Miyaoka--Yau inequality
\begin{equation}\label{eq:chen-ogiue}
 \bigl(2(n+1)c_2(X)-nc_1(X)^2\bigr)\cdot[\omega]^{n-2}\geq 0,
\end{equation}
and equality holds in \eqref{eq:chen-ogiue} if and only if 
the universal cover $X_\univ$ of $X$ is holomorphically isometric to $\C \PP^n$, $\C^n$, or $\BB^n$ up to scaling.
For the existence of K\"ahler--Einstein metrics on $X$, see \cite{Aub78,Yau78} when $K_X$ is ample and \cite{Yau78} when $c_1(X)=0$.

Let us explain why equality in \eqref{eq:chen-ogiue} implies that 
the universal cover $X_\univ$ is holomorphically isometric to $\C \PP^n$, $\C^n$, or $\BB^n$.
To see this, we first recall the definition of the Bochner tensor.
Let $g$ be a K\"ahler metric on $X$ and let $\omega$ be its K\"ahler form. Let $\Rm(\omega)$ be the Riemann curvature tensor of $g$.
The \emph{Bochner tensor} $\mathrm{B}(\omega)$ is the totally trace-free part of $\frac{1}{2\pi}\Rm(\omega)$. 
Then the Riemann curvature tensor $\Rm(\omega)$ decomposes orthogonally as follows:
\[
 \frac{1}{2\pi}\Rm(\omega)
 =\underbrace{\frac{S(\omega)}{2n(n+1)}\,\omega\mathbin{\odot}g}_{\text{scalar curvature}}
 +\underbrace{\frac{1}{n+2}\,\widetilde{\Ric}(\omega)\mathbin{\odot}g}_{\text{trace-free Ricci curvature}}
 +\underbrace{\mathrm{B}(\omega)}_{\text{Bochner tensor}}.
\]
Here $S(\omega)$ is the scalar curvature, $\widetilde{\Ric}(\omega)\coloneqq\Ric(\omega)-\frac{S(\omega)}{n}\omega$ is the trace-free Ricci tensor, and $\odot$ denotes the symmetrized product (see Subsection~\ref{sec:curvature}).
Following the Chern--Weil computation in \cite[Section~2]{CO75} (see also~\cite[Section~3]{Li16} and \cite[Section~4]{HI26}), we obtain
\begin{equation}\label{eq:chern-weil-intro}
 \bigl(2(n+1)c_2(X)-nc_1(X)^2\bigr)\cdot[\omega]^{n-2}
 =\frac{n+1}{n(n-1)}\int_X\abs{\mathrm{B}(\omega)}_\omega^2\,\omega^n
 -\frac{n}{(n-1)(n+2)}\int_X\abs{\widetilde{\Ric}(\omega)}_\omega^2\,\omega^n.
\end{equation}
Thus, for any K\"ahler--Einstein metric $\omega$, we obtain from $\widetilde{\Ric}(\omega)=0$
and  \eqref{eq:chern-weil-intro} that 
\[
 \bigl(2(n+1)c_2(X)-nc_1(X)^2\bigr)\cdot[\omega]^{n-2}
 \underalign{\eqref{eq:chern-weil-intro}}{=}
 \frac{n+1}{n(n-1)}\int_X\abs{\mathrm{B}(\omega)}_\omega^2\,\omega^n\geq 0.
\]
Therefore the Miyaoka--Yau inequality \eqref{eq:chen-ogiue} holds.
Moreover, if equality holds in \eqref{eq:chen-ogiue}, then $\mathrm{B}(\omega)=0$.
Since $\omega$ is K\"ahler--Einstein and $\mathrm{B}(\omega)=0$, $\omega$ has constant holomorphic sectional curvature (see Subsection~\ref{sec:curvature}), so by \cite{Haw53,Igu54}, the universal cover is holomorphically isometric to $\C \PP^n$, $\C^n$, or $\BB^n$.

By \cite{Haw53,Igu54}, we know the structure of the universal cover $X_\univ$ when $\omega$ is K\"ahler--Einstein and Bochner-flat ($\mathrm{B}(\omega)=0$).
What can we say about $X_\univ$ if we drop the K\"ahler--Einstein assumption and require only that $\omega$ be Bochner-flat?
The following structure theorem of Kamishima and Bryant answers this question.

\begin{thm}[{\cite[Corollary~B]{Kam94}, \cite[Corollary~5]{Bry01}}]\label{thm:kamishima-bryant}
Let $X$ be an $n$-dimensional compact K\"ahler manifold. Let $\omega$ be a K\"ahler form on $X$ and let $\pi\colon X_{\univ}\to X$ be the universal cover.
Then $\omega$ is Bochner-flat if and only if $(X_{\univ},\pi^*\omega)$ is holomorphically isometric to one of the following models for some $c>0$.
\begin{enumerate}[label=(\alph*),font=\normalfont,noitemsep]
 \item $(\C^n,\omega_{\mathrm{Euc}})$, with the Euclidean metric $\omega_{\mathrm{Euc}}$.
 \item $(\C \PP^n,\tfrac{2}{c}\omega_{\mathrm{FS}})$, with the Fubini--Study metric $\omega_{\mathrm{FS}}$ and $H_{\frac{2}{c}\omega_{\mathrm{FS}}}=c$.
 \item $(\BB^n,\tfrac{2}{c}\omega_{\mathrm{hyp}})$, with the complex hyperbolic metric $\omega_{\mathrm{hyp}}$ and $H_{\frac{2}{c}\omega_{\mathrm{hyp}}}=-c$.
 \item $(\C \PP^p\times\BB^q,\tfrac{2}{c}\omega_{\mathrm{FS}}\oplus\tfrac{2}{c}\omega_{\mathrm{hyp}})$, with $p,q>0$ and $p+q=n$.
\end{enumerate}
Here $H_\omega$ denotes the holomorphic sectional curvature of $\omega$.
\end{thm}

The Miyaoka--Yau inequality and the uniformization theorem in the equality case have been extended to compact klt K\"ahler varieties in several settings.
Let $X$ be a compact klt K\"ahler variety with $K_X$ ample. By \cite{GKPT19b,GKPT20},  $X$ satisfies the $\Q$-Miyaoka--Yau inequality.
If equality holds, then there exists a finite quasi-\'etale cover $\gamma\colon Y\to X$ such that $Y$ is smooth and its universal cover $Y_{\univ}$ is biholomorphic to $\BB^n$.
(See also \cite{GKP16,LT18,CGG24,FO25,GP26,ZZZ26} when $K_X\equiv 0$ and \cite{GKP22,DGP24} for K\"ahler--Einstein $\Q$-Fano varieties.)
The diagrams below summarize earlier results on uniformization and include two results of this paper (Theorem~\ref{thm:main} and Corollary~\ref{cor:space-forms}).

\medskip
\noindent\begin{minipage}{\linewidth}
\centering
\begin{tikzpicture}[
  x=0.96pt,y=1pt,
  every node/.style={font=\footnotesize,align=center,inner sep=2pt},
  reason/.style={font=\scriptsize},
  implication/.style={->,>=stealth,line width=.6pt,shorten >=1pt,shorten <=1pt},
  heading/.style={anchor=west,font=\small\bfseries,inner sep=0pt},
  cover/.style={anchor=west,inner xsep=3pt}
]
\node[heading] at (0,0) {Compact K\"ahler manifold $X$};
\draw[black!45] (0,-9) -- (428,-9);
\node (my) at (35,-32) {Miyaoka--Yau\\equality, KE};
\node (bf) at (151,-32) {$\mathrm{B}(\omega)=0\;\mathord{+}\;\mathrm{KE}$};
\node (h) at (243,-32) {$H_\omega=\mathrm{const.}$};
\node[cover] (X) at (316,-32) {$X_{\univ}\simeq\C \PP^n,\ \C^n\text{ or }\BB^n$};
\draw[implication] (my) -- node[reason,above] {\cite{CO75}}
  node[reason,below] {\eqref{eq:chern-weil-intro}} (bf);
\draw[implication] (bf) -- node[reason,above] {\S\ref{sec:curvature}} (h);
\draw[implication] (h) -- node[reason,above] {\cite{Haw53}}
  node[reason,below] {\cite{Igu54}} (X);
\draw[implication] (bf.south) to[out=-90,in=180] (175,-58)
  -- node[reason,above] {Kamishima--Bryant}
     node[reason,below] { \cite{Kam94,Bry01}} (313,-58)
  to[out=0,in=-90] ([xshift=-36pt]X.south);

\node[heading] at (0,-86) {Compact klt K\"ahler variety $X$};
\node[anchor=east,inner sep=0pt] at (428,-86) {Finite quasi-\'etale cover $\gamma\colon Y\to X$ with $Y$ smooth};
\draw[black!45] (0,-95) -- (428,-95);
\node (qmy) at (35,-145) {$\Q$-Miyaoka--Yau\\ equality, KE};
\node (kbf) at (151,-145) {$\mathrm{B}(\omega)=0\;\mathord{+}\;\mathrm{KE}$};
\node (kh) at (243,-145) {$H_\omega=\mathrm{const.}$};
\node[cover] (Y) at (316,-145) {$Y_{\univ}\simeq\C \PP^n,\ \C^n\text{ or }\BB^n$};
\draw[implication] (qmy.north) to[out=90,in=180] (54,-118)
  -- node[reason,above] {\cite{GKPT19b,GKPT20,GKP16,LT18,GKP22,DGP24,CGG24,FO25,GP26,ZZZ26}} (384,-118)
  to[out=0,in=90] ([xshift=35pt]Y.north);
\draw[implication] (kbf) -- node[reason,above] {\S\ref{sec:curvature}} (kh);
\draw[implication] (kh) -- node[reason,above] {\textbf{Cor.~\ref{cor:space-forms}}} (Y);
\draw[implication,line width=.9pt] (kbf.south) to[out=-90,in=180] (175,-171)
  -- node[above] {\textbf{Main Theorem~\ref{thm:main}}} (313,-171)
  to[out=0,in=-90] ([xshift=-36pt]Y.south);
\end{tikzpicture}\par\smallskip
\raggedright\footnotesize
\end{minipage}\par\medskip

In the upper diagram, equality in the Miyaoka--Yau inequality is equivalent to $\mathrm{B}(\omega)=0$ for a K\"ahler--Einstein metric $\omega$.
In the lower diagram, the uniformization theorem of \cite{GKPT19b,GKPT20} starts from a numerical equality, namely equality in the $\Q$-Miyaoka--Yau inequality.
When can we instead deduce the uniformization of $X$ from a Bochner-flat metric on $X_{\reg}$?
Our main result answers this question by extending the Kamishima--Bryant theorem (Theorem~\ref{thm:kamishima-bryant}) to compact klt K\"ahler varieties.

\begin{thm}\label{thm:main}
Let $X$ be an $n$-dimensional compact klt K\"ahler variety.
Assume that $X_{\reg}$ carries a Bochner-flat K\"ahler metric $g$ of constant scalar curvature.

Then there exists a finite quasi-\'etale Galois cover $\gamma\colon Y\to X$ such that $Y$ is smooth and the pullback $\gamma^*g$ extends uniquely to a smooth complete Bochner-flat K\"ahler metric $\overline g$ on $Y$.
Moreover, for the universal cover $\pi\colon Y_{\univ}\to Y$, $ (Y_{\univ},\pi^*\overline\omega)$ is holomorphically isometric to one of the following four models as in Theorem~\ref{thm:kamishima-bryant}.
\begin{equation}\label{eq:universal-cover}
\begin{aligned}
  (\C^n,\omega_{\mathrm{Euc}}),\quad
 (\C \PP^n,\tfrac{2}{c}\omega_{\mathrm{FS}}),\quad
 (\BB^n,\tfrac{2}{c}\omega_{\mathrm{hyp}}), \quad
 (\C \PP^p\times\BB^q,\tfrac{2}{c}\omega_{\mathrm{FS}}\oplus\tfrac{2}{c}\omega_{\mathrm{hyp}}).
\end{aligned}
\end{equation}

Conversely, if $g$ is a K\"ahler metric on $X_{\reg}$ and, for some finite quasi-\'etale Galois cover $\gamma\colon Y\to X$ with $Y$ smooth, $\gamma^*g$ extends to a K\"ahler metric $\overline g$ on $Y$ with universal cover as in \eqref{eq:universal-cover}, then $g$ is Bochner-flat with constant scalar curvature.
\end{thm}

When $X$ is smooth as in Theorem~\ref{thm:kamishima-bryant}, constant scalar curvature follows from Bochner-flatness.
However, when $X$ is singular as in Theorem~\ref{thm:main}, the constant scalar curvature assumption is essential.
Indeed, for the weighted projective plane $X=\PP(1,1,2)$, $X_{\reg}$ carries a Bochner-flat K\"ahler metric with nonconstant scalar curvature, but $X$ admits no finite quasi-\'etale cover by a smooth variety (see Subsection~\ref{sec:examples}).

As a corollary, we obtain a structure theorem for compact klt K\"ahler varieties $X$ where $X_{\reg}$ admits a K\"ahler metric of constant holomorphic sectional curvature.
\begin{cor}\label{cor:space-forms}
Let $X$ be an $n$-dimensional compact klt K\"ahler variety.
Let $g$ be a K\"ahler metric on $X_{\reg}$ and let $\omega$ be its K\"ahler form.
Assume that $g$ has constant holomorphic sectional curvature, that is, $H_\omega\equiv c$ for some $c\in\R$.

Then there exists a finite quasi-\'etale cover $\gamma\colon Y\to X$ such that $Y\simeq\C \PP^n$ if $c>0$, $Y$ is a complex torus if $c=0$, and $Y$ is a smooth compact ball quotient if $c<0$.
\end{cor}

Our second corollary concerns the $\Q$-Miyaoka--Yau inequality.
We extend the reverse Miyaoka--Yau inequality in \cite[(4.7)]{CL81} to compact klt K\"ahler varieties.

\begin{cor}\label{cor:reverse-my}
Let $X$ be an $n$-dimensional compact klt K\"ahler variety. Let $g$ be a Bochner-flat K\"ahler metric of constant scalar curvature on $X_{\reg}$.
Then for every K\"ahler class $\alpha$ on $X$, we have
\begin{equation}\label{eq:reverse-my}
 \bigl(2(n+1)\hc_2(X)-n\hc_1(X)^2\bigr)\cdot \alpha^{n-2}\leq 0,
\end{equation}
with equality if and only if $g$ has constant holomorphic sectional curvature.
\end{cor}

We give a sketch of the proof of Theorem~\ref{thm:main}. Take a maximally quasi-\'etale Galois cover $\gamma\colon Y\to X$ by \cite{GKP16}.
Following \cite{GKPT19b,GKPT20}, we construct a harmonic bundle $G$ on $X_{\reg}$ such that
$\gamma^{*}G$ extends to a locally free sheaf $\mathcal{G}$ on $Y$ and $\mathcal{G}$ contains the reflexive tangent sheaf $\cT_Y$ locally as a direct summand, 
thanks to  \cite{ZZZ26}.
Then, by \cite{GKKP11,KS21}, $Y$ is smooth.
We extend $\gamma^*g$ using developing maps and apply Theorem~\ref{thm:kamishima-bryant}.

\medskip
\noindent{\bfseries Acknowledgments.}
The author would like to thank Prof. Yoshinobu Kamishima for answering his questions and sharing his papers.
He would also like to thank Prof. Tomoyuki Hisamoto for inspiring this work. The proofs in \cite[Sections~3 and~4]{HI26} sparked the author's interest in Bochner curvature.

The author was supported by a Grant-in-Aid for Early-Career Scientists
(JSPS KAKENHI Grant Number JP22K13907).
The author thanks OpenAI for providing complimentary access to ChatGPT through the ChatGPT for Academic Researchers program.

\section{Preliminaries}\label{sec:prelim}
Throughout this paper, we work over $\C$ and assume that $\dim X=n\geq 2$.
By an analytic variety, 
we mean a reduced and irreducible complex space.
We call a normal analytic variety $X$ a klt variety if $(X,0)$ is klt.
We denote a K\"ahler metric by $g$ and its associated K\"ahler form by $\omega$.

\subsection{Bochner-flat K\"ahler metrics}\label{sec:curvature}
Let $X$ be an $n$-dimensional complex manifold. Let $g$ be a K\"ahler metric on $X$.
We always use the Einstein summation convention.
As in \cite[Appendix~A.0.1]{HI26}, we write the Chern curvature of $(T_X,g)$ as
\[
 F_g=\dbar(g^{-1}\partial g)
 =R^j_{i k\bar l}\frac{\partial}{\partial z^j}\otimes dz^i
 \otimes (dz^k\wedge d\bar z^l)
\]
in local holomorphic coordinates $(z^1,\ldots,z^n)$ on $X$.
Writing $\omega=\sqrt{-1}g_{i\bar j}\,dz^i\wedge d\bar z^j$, we set
\[
 \Rm(\omega)_{i\bar j k\bar l}\coloneqq R_{i\bar j k\bar l}
 \coloneqq g_{p\bar j}R^p_{i k\bar l}
 \quad\text{and}\quad
 R_{i\bar j}\coloneqq g^{k\bar l}R_{i\bar j k\bar l}.
\]
We define the Ricci form and the scalar curvature of $\omega$ by
\[
 \Ric(\omega)\coloneqq\frac{\sqrt{-1}}{2\pi}R_{i\bar j}\,dz^i\wedge d\bar z^j
 \quad\text{and}\quad
 S(\omega)\coloneqq\tr_\omega\Ric(\omega)
 =\frac{1}{2\pi}g^{i\bar j}R_{i\bar j}.
\]
Thus $\Ric(\omega)_{i\bar j}=\frac{1}{2\pi}R_{i\bar j}$ and $[\Ric(\omega)]=c_1(X)$.
For $x\in X$ and $0\neq v\in T_xX$, the holomorphic sectional curvature $H_\omega$ in the direction of $v$ is defined by
\[
 H_\omega(v)\coloneqq
 \frac{R_{i\bar j k\bar l}v^i\overline{v^j}v^k\overline{v^l}}{|v|_g^4}.
\]
For a $(1,1)$-form $\alpha$ on $X$, we define $\sharp^\omega\alpha\colon T_X\to T_X$ by
$\omega((\sharp^\omega\alpha)u,\bar v)=\alpha(u,\bar v)$ for $u,v\in T_xX$ and $x\in X$.
In particular, the Ricci endomorphism is
\[
 \sharp^\omega\Ric(\omega)
 =\frac{1}{2\pi}g^{i\bar k}R_{j\bar k}\,dz^j\otimes\frac{\partial}{\partial z^i}.
\]

According to \cite[Section~4, after (4.6)]{HI26}, we define the Bochner tensor by
\begin{equation}\label{eq:bochner}
\begin{aligned}
 \mathrm{B}(\omega)_{i\bar j k\bar l}
 \coloneqq{}&\frac{1}{2\pi}\Rm(\omega)_{i\bar j k\bar l}
 -\frac{1}{n+2}(\Ric(\omega)\mathbin{\odot}g)_{i\bar j k\bar l}
 +\frac{S(\omega)}{(n+1)(n+2)}
 (g_{i\bar j}g_{k\bar l}+g_{i\bar l}g_{k\bar j}).
\end{aligned}
\end{equation}
Here we set
\(
 (\Ric(\omega)\mathbin{\odot}g)_{i\bar j k\bar l}
 \coloneqq\frac{1}{2\pi}\bigl(
 R_{i\bar j}g_{k\bar l}+R_{i\bar l}g_{k\bar j}
 +g_{i\bar j}R_{k\bar l}+g_{i\bar l}R_{k\bar j}\bigr).
\)
Notice that $\mathrm{B}(\omega)$ is the totally trace-free part of $\frac{1}{2\pi}\Rm(\omega)$. 
We say that $\omega$ is \emph{Bochner-flat} if $\mathrm{B}(\omega)=0$.

We can easily check that $\omega$ is K\"ahler--Einstein and
Bochner-flat if and only if $\omega$ has constant holomorphic
sectional curvature. 
Indeed, 
if $\Ric(\omega)=\lambda\omega$ for some $\lambda\in\R$, then
$R_{i\bar j}=2\pi\lambda g_{i\bar j}$ and $S(\omega)=n\lambda$, and finally we obtain
\[
 \mathrm{B}(\omega)_{i\bar j k\bar l}
 \underalign{\eqref{eq:bochner}}{=}\frac{1}{2\pi}\Rm(\omega)_{i\bar j k\bar l}
 -\frac{\lambda}{n+1}(g_{i\bar j}g_{k\bar l}+g_{i\bar l}g_{k\bar j}).
\]
Thus if $\mathrm{B}(\omega)=0$ and $\omega$ is K\"ahler--Einstein,
then $H_\omega(v)=\frac{4\pi\lambda}{n+1}$ for every $x\in X$ and $0\neq v\in T_xX$.
Conversely, if $H_\omega=c$ for some constant $c$, then 
\(
 R_{i\bar j k\bar l}=\frac{c}{2}(g_{i\bar j}g_{k\bar l}+g_{i\bar l}g_{k\bar j}).
\)
Hence $\mathrm{B}(\omega)=0$.
Moreover, by contracting with $g^{k\bar l}$, we obtain $\Ric(\omega)=\frac{(n+1)c}{4\pi}\omega$.

\subsection{Models}\label{sec:local-symmetry}\label{sec:model-charts}


\begin{defn}\label{def:model}
For $p\geq 1$ and $c\in\R$, set 
\[
 (M_c^p,\omega_c^p)
 \coloneqq
 \begin{cases}
  (\C \PP^p,\frac{2}{c}\omega_{\mathrm{FS}}) & \text{if } c>0,\\
  (\C^p,\omega_{\mathrm{Euc}}) & \text{if } c=0,\\
  (\BB^p,\frac{2}{|c|}\omega_{\mathrm{hyp}}) & \text{if } c<0.
 \end{cases}
\]
A \emph{model} is an $n$-dimensional K\"ahler manifold of the form
\[
 (M_c^p\times M_{-c}^q,\omega_c^p\oplus\omega_{-c}^q)
 \quad (p,q\geq 0,\ p+q=n,\ c\geq 0).
\]
\end{defn}
Let $X$ be an $n$-dimensional connected complex manifold. Let $\omega$ be a Bochner-flat K\"ahler form of constant scalar curvature on $X$.
By \cite[Proposition~1]{Bry01} (see also \cite{Mat69} and \cite{MT73}), $(X,\omega)$ is locally symmetric and each point of $X$ has a neighborhood holomorphically isometric to an open subset of a model.

Let $X$ be a connected complex manifold and let $\omega$ be a K\"ahler form on $X$. Assume that $(X,\omega)$ is locally
holomorphically isometric to a model $(N,\omega_N)$.
We now consider the changes of coordinates of $X$ on the same model.
Let $\varphi_i\colon U_i\to N$ $(i=1,2)$ be holomorphic isometries from open sets $U_i\subseteq X$ onto open subsets of $N$.
Fix a connected component $V$ of $U_1\cap U_2$.
The change of coordinates $F=\varphi_2\circ\varphi_1^{-1}\colon\varphi_1(V)\to\varphi_2(V)$ satisfies $F^*\omega_N=\omega_N$.
\[
\xymatrix@C=2em@R=2em{
 & V \ar[dl]_{\varphi_1|_V} \ar[dr]^{\varphi_2|_V} & \\
 \varphi_1(V) \ar[rr]_{F} && \varphi_2(V)
}
\]
Then the change of coordinates is given by
\begin{equation}\label{eq:models}
\begin{aligned}
 F(z,w)&=(f(z),h(w)), & (f,h)&\in\PU(p+1)\times\PU(q,1)
 &\text{if } N&=\C \PP^p\times\BB^q,\\
 F(z)&=Az+b, & (A,b)&\in\mathrm{U}(n)\times\C^n
 &\text{if } N&=\C^n.
\end{aligned}
\end{equation}

\subsection{Maximally quasi-\'etale covers and $\Q$-Chern classes}
For further details,  see \cite[Sections~2.2 and~2.3]{IMM24}.
Let $X$ be a normal analytic variety. An open subset $U\subseteq X$ is \emph{big} if $X\setminus U$ is an analytic subset of codimension at least two.
For a coherent sheaf $\cE$ on $X$, we write $\cE^\vee\coloneqq\SheafHom{\OO_X}(\cE,\OO_X)$.
We say that $\cE$ is \emph{reflexive} if the natural morphism $\cE\to\cE^{\vee\vee}$ is an isomorphism.
For a morphism $\gamma\colon Y\to X$ from a normal analytic variety $Y$, the reflexive pullback of $\cE$ is $\gamma^{[*]}\cE\coloneqq(\gamma^*\cE)^{\vee\vee}$.
If $\cE$ and $\cF$ are reflexive sheaves on $X$, then $\SheafHom{\OO_X}(\cE,\cF)$ is reflexive.
Hence every morphism $\cE|_U\to\cF|_U$ on a big open subset $U\subseteq X$ extends uniquely to a morphism $\cE\to\cF$.
We write $\Omega_X^{[p]}\coloneqq(\Omega_X^p)^{\vee\vee}$ for the sheaf of reflexive $p$-forms and $\cT_X\coloneqq(\Omega_X^1)^\vee=(\Omega_X^{[1]})^\vee$ for the tangent sheaf of $X$.

A finite surjective morphism $\gamma\colon Y\to X$ of normal analytic varieties is \emph{quasi-\'etale} if it is \'etale over a big open subset of $X$.
By purity of the branch locus, the restriction $\gamma^{-1}(X_{\reg})\to X_{\reg}$ is \'etale.
If $\gamma$ is quasi-\'etale and $X$ is klt, then $K_X$ is $\Q$-Cartier, $K_Y=\gamma^*K_X$ and $Y$ is klt.

We say that $X$ is \emph{maximally quasi-\'etale} if the inclusion $X_{\reg}\hookrightarrow X$ induces an isomorphism
$\widehat\pi_1(X_{\reg})\to\widehat\pi_1(X)$ of the profinite completions of the topological fundamental groups.
We call a finite quasi-\'etale cover $\gamma\colon Y\to X$ \emph{maximally quasi-\'etale} if $Y$ is maximally quasi-\'etale.
 By \cite[Theorem~1.5]{GKP16}, \cite[Theorem~2.5]{FO25} and \cite[Theorem~4.4]{ZZZ26}, any compact klt analytic variety admits a maximally quasi-\'etale Galois cover.

For an $n$-dimensional compact klt K\"ahler variety $X$, we denote by
$\hc_1(X)\in H^2(X,\R)$ and $\hc_2(X)\in H^{2n-4}(X,\R)^\vee$
the first and second $\Q$-Chern classes of the reflexive tangent sheaf $\cT_X$, respectively.
For the definitions, see \cite[Section~3]{GKPT19b} and \cite[Definitions~5.1 and~5.2]{GK20}.

\subsection{Harmonic bundles and Higgs sheaves}
We refer to  \cite[Section~3]{GKPT20} for the definitions and results on harmonic bundles.
Let $M$ be a complex manifold and let $(E,\dbar_E,\theta)$ be a Higgs bundle on $M$, i.e. $E$ is a holomorphic vector bundle on $M$, $\dbar_E$ is the associated Dolbeault operator on $E$, and $\theta\colon E\to E\otimes\Omega_M^1$ is holomorphic and satisfies $\theta\wedge\theta=0$.
Following \cite[Definition~3.1]{GKPT20}, we call $(E,\dbar_E,\theta,h)$ a \emph{harmonic bundle} if $h$ is a Hermitian metric on $E$ such that the connection
\begin{equation}\label{eq:harmonic}
 \nabla=D_h+\theta+\theta^{*h}
\end{equation}
is flat.
Here $D_h$ is the Chern connection of $(E,\dbar_E,h)$ and $\theta^{*h}$ is the adjoint of $\theta$ with respect to $h$.
A harmonic metric in our terminology is called a pluri-harmonic metric in \cite[Definition~3.1]{ZZZ26}.

We now consider Higgs sheaves on possibly singular analytic varieties.
Let $X$ be a normal analytic variety.
As in \cite[Definition~5.1]{GKPT19b}, a \emph{Higgs sheaf} $(\cH,\theta)$ on $X$ consists of a coherent sheaf $\cH$ on $X$ and an $\OO_X$-linear morphism $\theta\colon\cH\to\cH\otimes\Omega_X^{[1]}$ such that the induced morphism $\theta\wedge\theta\colon\cH\to\cH\otimes\Omega_X^{[2]}$ vanishes.
We say that $(\cH,\theta)$ is reflexive (resp.\ locally free) if $\cH$ is reflexive (resp.\ locally free).

We recall the following result, which was proved in \cite[Proposition~3.17]{GKPT20} in the projective case under the additional assumption that the harmonic metric is tame and purely imaginary.

\begin{prop}[{\cite[Proposition~4.14~(a)]{ZZZ26}}]\label{prop:tpi-extension}
Let $X$ be a compact klt K\"ahler variety and let $\gamma\colon Y\to X$ be a maximally quasi-\'etale Galois cover.
Let $\cE$ be a reflexive sheaf on $X$ whose restriction to $X_{\reg}$ is locally free.
Assume that the Higgs bundle $(\cE|_{X_{\reg}},\theta)$ admits a harmonic metric for some Higgs field $\theta$ on $\cE|_{X_{\reg}}$.
Then $\gamma^{[*]}\cE$ is locally free on $Y$.
\end{prop}

\section{Proof of Theorem~\ref{thm:main}}

Throughout this section, unless otherwise stated, we assume that $X$ is an $n$-dimensional compact klt K\"ahler variety.
We first prove the converse in Theorem~\ref{thm:main}. By Theorem~\ref{thm:kamishima-bryant}, the metric $\overline g$ on $Y$ is Bochner-flat and has constant scalar curvature. Since $\gamma\colon Y\to X$ is \'etale over $X_{\reg}$, the same holds for $g$ on $X_{\reg}$.

For the forward implication, fix a Bochner-flat K\"ahler metric $g$ of constant scalar curvature on $X_{\reg}$. 
By \cite[Theorem~1.5]{GKP16}, \cite[Theorem~2.5]{FO25} and \cite[Theorem~4.4]{ZZZ26}, we can choose a maximally quasi-\'etale Galois cover $\gamma\colon Y\to X$. 
We show that $Y$ is smooth and then extend $\gamma^*g$ to a smooth K\"ahler metric on $Y$ as follows:
\begin{itemize}
\item In Subsection~\ref{sec:smoothness}, we show that $Y$ is smooth, so this $\gamma\colon Y\to X$ gives the desired cover.
\item In Subsection~\ref{sec:extension}, we extend $\gamma^*g$ to a smooth K\"ahler metric on $Y$ and complete the proof of Theorem~\ref{thm:main}.
\end{itemize}

\subsection{Smoothness of $Y$}\label{sec:smoothness}
Following the approach of \cite{GKPT19b,GKPT20}, we construct a harmonic bundle $G$ on $X_{\reg}$  such that the pullback of the underlying holomorphic vector bundle of $G$ extends to a locally free sheaf $\mathcal{G}$ on $Y$ and  $\cT_Y$ is locally a direct summand of $\mathcal{G}$.

\subsubsection{Local models and the flat case}\label{sec:flat}
By \cite[Proposition~1]{Bry01}, $(X_{\reg},\omega)$ is locally symmetric and each point $x\in X_{\reg}$ has a neighborhood holomorphically isometric to an open subset of a model as in Definition~\ref{def:model}.
(Here we use the assumption that $g$ has constant scalar curvature.)

We show that we can choose the same model for all $x\in X_{\reg}$.
Since 
$X_{\reg}$ is connected and $\nabla^g(\sharp^\omega\Ric(\omega))=0$ by local symmetry, the eigenvalues of the Ricci endomorphism $\sharp^\omega\Ric(\omega)$ and their multiplicities are constant on $X_{\reg}$.
Fix $x\in X_{\reg}$ and write the model at $x$ as $(M_c^p\times M_{-c}^q, \omega_c^p \oplus \omega_{-c}^q)$ with $p+q=n$ and $c\geq 0$.
By Subsection~\ref{sec:curvature}, we have
\[
\Ric(\omega_c^p \oplus \omega_{-c}^q)
=\frac{(p+1)c}{4\pi}\omega_c^p
\oplus
\left(-\frac{(q+1)c}{4\pi}\right)\omega_{-c}^q.
\]
Hence, if \(c>0\), the eigenvalues and their multiplicities uniquely determine \(p,q\) and \(c\). If \(c=0\), the model is holomorphically isometric to \(\C^n\).
Throughout this section, we fix a model
\[
 (N,\omega_N)=(M_c^p\times M_{-c}^q,\omega_c^p\oplus\omega_{-c}^q)
 \quad (p,q\geq 0,\ p+q=n,\ c\geq 0)
\]
such that $(X_{\reg},\omega)$ is locally holomorphically isometric to $(N,\omega_N)$.

Since $\gamma$ is quasi-\'etale, we have
\begin{equation}\label{eq:tangent-pullback}
\cT_Y\simeq\gamma^{[*]}\cT_X.
\end{equation}
Suppose first that $c=0$.
We equip the holomorphic vector bundle $T_{X_{\reg}}$ with the zero Higgs field $\theta=0$ and the Hermitian metric $g$.
Since $(X_{\reg},\omega)$ is locally holomorphically isometric to $\C^n$ with the Euclidean metric, the Chern connection $D_g$ of $(T_{X_{\reg}},g)$ is flat.
Thus the connection in \eqref{eq:harmonic} is $D_g+\theta+\theta^{*g}=D_g$, so $g$ is a harmonic metric on $(T_{X_{\reg}},0)$.
Applying Proposition~\ref{prop:tpi-extension}  to $\cE=\cT_X$ with $\theta=0$ on $X_{\reg}$, we obtain that $\gamma^{[*]}\cT_X$ is locally free.
By \eqref{eq:tangent-pullback}, $\cT_Y$ is locally free.
Since $Y$ is klt, the Lipman--Zariski theorem (\cite[Theorem~6.1]{GKKP11}, \cite[Theorem~1.13]{KS21}) implies that $Y$ is smooth.

\subsubsection{Splitting of the tangent sheaf}\label{sec:splitting}
We now assume that $c>0$.
By Subsubsection~\ref{sec:flat}, the Ricci endomorphism $\sharp^\omega\Ric(\omega)$ is parallel, that is, $\nabla^g(\sharp^\omega\Ric(\omega))=0$.
Since $(\nabla^g)^{0,1}=\dbar_{T_{X_{\reg}}}$, it is a holomorphic endomorphism of $T_{X_{\reg}}$.
Set
\[
\begin{aligned}
 F_+\coloneqq\ker\left(\sharp^\omega\Ric(\omega)-\frac{(p+1)c}{4\pi}\,\id\right)
 \quad
 F_-\coloneqq\ker\left(\sharp^\omega\Ric(\omega)+\frac{(q+1)c}{4\pi}\,\id\right).
\end{aligned}
\]
By the formula for the Ricci form in Subsubsection~\ref{sec:flat}, 
$F_+$ (resp.~$F_-$) has rank $p$ (resp.~$q$) at every point of $X_{\reg}$.
Thus, both $F_+$ and $F_-$ are holomorphic subbundles. 
Moreover, from $c>0$, we have the holomorphic splitting
\(
 T_{X_{\reg}}=F_+\oplus F_-.
\)

Let $j\colon X_{\reg}\hookrightarrow X$ be the inclusion and set $\cF_\pm\coloneqq j_*F_\pm$.
Since $\cT_X$ is reflexive and $\codim_X X_{\sing}\geq 2$, we have
$\cT_X\simeq j_*T_{X_{\reg}}=\cF_+\oplus\cF_-$.
Thus $\cF_+$ and $\cF_-$ are coherent and reflexive as direct summands of $\cT_X$.
To apply Proposition~\ref{prop:tpi-extension}, 
we will construct a reflexive sheaf $\cE_+$ and a reflexive Higgs sheaf $(\cE_-,\theta_-)$ on $X$ such that
\begin{enumerate}
  \item $\cT_X$ is locally a direct summand of $\SheafEnd(\cE_+)\oplus\SheafEnd(\cE_-)$ on $X$.
  \item $\bigl(\SheafEnd(\cE_+)|_{X_{\reg}},0\bigr)\oplus
 \bigl(\SheafEnd(\cE_-)|_{X_{\reg}},\ad\theta_-\bigr)$
admits a harmonic metric on $X_{\reg}$. 
\end{enumerate}
We omit the terms involving $\cE_+$ if $p=0$ and those involving $\cE_-$ if $q=0$.

\subsubsection{The positive factor}\label{sec:positive}
If $p=0$, we skip this subsubsection and go to 
Subsubsection~\ref{sec:negative}. 
We may assume that $p>0$.
\begin{prop}
\label{prop:positive}
There exists a reflexive sheaf $\cE_+$ of rank $p+1$ on $X$ satisfying the following properties.
\begin{enumerate}
 \item There is an analytically locally split exact sequence
 \[
  0\longrightarrow\OO_X\longrightarrow \cE_+\longrightarrow\cF_+\longrightarrow0.
 \]
 \item The vector bundle $\SheafEnd(\cE_+)|_{X_{\reg}}$ is unitary flat.
\end{enumerate}
\end{prop}

\begin{proof}
Since $X$ is klt, we can choose $m \in \N$ such that $-mK_X$ is Cartier and set
\begin{equation}\label{eq:eta}
 \eta_+\coloneqq\frac{1}{m(p+1)}c_1\bigl(\OO_X(-mK_X)\bigr)\in H^1(X,\Omega_X^1).
\end{equation}
As in \cite[Construction~4.1 and Remark~4.2]{GKP22}, under the identification
$H^1(X,\Omega_X^1)=\operatorname{Ext}^1_{\OO_X}(\OO_X,\Omega_X^1)$, we can take the following extension corresponding to $\eta_+$:
\begin{equation}\label{eq:positive-extension}
 0\longrightarrow\Omega_X^1\longrightarrow \cW\xrightarrow{\rho}\OO_X\longrightarrow0.
\end{equation}
Since $\OO_X$ is locally free, this sequence splits analytically locally.
Its dual is therefore exact and analytically locally split.
Let $\pi\colon \cW^\vee\to\cT_X$ be the surjection and set $\cE_+\coloneqq\pi^{-1}(\cF_+)$.
\[
\xymatrix@C=1.5em@R=1.3em{
 0\ar[r]&\OO_X\ar[r]\ar@{=}[d]&\cE_+\ar[r]\ar@{^{(}->}[d]&\cF_+\ar[r]\ar@{^{(}->}[d]&0\\
 0\ar[r]&\OO_X\ar[r]&\cW^\vee\ar[r]_{\pi}&\cT_X\ar[r]&0.
}
\]
On each open set $V\subseteq X$ where the bottom row splits, the top row splits as well, so
\begin{equation}\label{eq:localpositive}
 \cE_+|_V\simeq\OO_V\oplus\cF_+|_V.
\end{equation}
Thus $\cE_+$ is reflexive of rank $p+1$ and satisfies (1).

To prove (2), we construct local holomorphic trivializations of $\cE_+|_{X_{\reg}}$ in which the transition matrices are scalar multiples of constant unitary matrices.
As in Subsection~\ref{sec:model-charts}, take two holomorphic isometry charts
$\varphi_i\colon U_i\to\C \PP^p\times\BB^q$ on $X_{\reg}$ and a connected component $V$ of $U_1\cap U_2$.
Consider the commutative diagram
\[
\xymatrix@C=2em@R=1.5em{
 & V \ar[dl]_{\varphi_1|_V} \ar[dr]^{\varphi_2|_V} & \\
 \C \PP^p\times\BB^q \supset \varphi_1(V) \ar[rr]_{F} && \varphi_2(V) \subset \C \PP^p\times\BB^q
}
\]
By \eqref{eq:models}, the change of coordinates $F$ is given by
\[
 F(z,w)=(f(z),h(w)),\qquad (f,h)\in\PU(p+1)\times\PU(q,1).
\]
(If $q=0$, we omit $w$ and $h$ and set $\det dh=1$.)

After shrinking the charts, take affine coordinates $(z,w)$ on $U_1$ and $(z',w')$ on $U_2$ with $z'=f(z)$ and $w'=h(w)$ on $V$.
Then the local frame of $\OO_{X_{\reg}}(-mK_{X_{\reg}})$ on $U_1$ is
\[
 e_1=\left(
 \frac{\partial}{\partial z^1}\wedge\cdots\wedge\frac{\partial}{\partial z^p}
 \wedge\frac{\partial}{\partial w^1}\wedge\cdots\wedge\frac{\partial}{\partial w^q}
 \right)^{\otimes m}.
\]
We also define the local frame $e_2$ on $U_2$ similarly.
Notice that $e_1 = (\det df\det dh)^m e_2$.

For $i=1,2$, let $\sigma_i\in H^0(U_i,\cW)$ be the section corresponding to a local splitting of $\rho|_{U_i}$ in \eqref{eq:positive-extension}.
The cocycle $\{\sigma_i-\sigma_j\}$ represents the extension class of \eqref{eq:positive-extension}, which  is also represented by $\{\frac{1}{m(p+1)}d\log\bigl((\det df\det dh)^m\bigr)\}$ from \eqref{eq:eta}.
Thus, after modifying $\sigma_i$, we obtain
\begin{equation}\label{eq:positive-splitting}
 \sigma_1-\sigma_2
 =\frac{1}{m(p+1)}d\log\bigl((\det df\det dh)^m\bigr).
\end{equation}
Let $\sigma_1^\vee,(dz^1)^\vee,\ldots,(dz^p)^\vee,(dw^1)^\vee,\ldots,(dw^q)^\vee$
be the local frame of $\cW^\vee|_{U_1}$ on $U_1$. 
Then we have
\[
 \cE_+|_{U_1}=\pi^{-1}(\cF_+)|_{U_1}
 =\{u\in\cW^\vee|_{U_1}\mid u(dw^j)=0\text{ for }1\leq j\leq q\}.
\]
In particular, $\sigma_1^\vee,(dz^1)^\vee,\ldots,(dz^p)^\vee$ form a frame of $\cE_+|_{U_1}$.
We define a holomorphic trivialization
\[
\Phi_1\colon\cE_+|_{U_1}\rightarrow \OO_{U_1}^{\oplus(p+1)}
\quad
 \Phi_1(u)\coloneqq u(\sigma_1)(1,z^1,\ldots,z^p)+(0,u(dz^1),\ldots,u(dz^p)).
\]
$\Phi_1$ is an isomorphism since $\Phi_1$ sends $\sigma_1^\vee$ to $(1,z^1,\ldots,z^p)$ and $(dz^j)^\vee$ to the $(j+1)$-st standard basis vector. We define $\Phi_2$ on $U_2$ in the same way.

Choose a unitary matrix $A\in\mathrm{U}(p+1)$ representing $f\in\PU(p+1)$.
We regard tuples in $\C^{p+1}$ as column vectors.
For $x\in V$, we have $z'(x)=f(z(x))$ in the affine charts, so
\[
 A(1,z^1(x),\ldots,z^p(x))
 =\ell(x)(1,z^{\prime 1}(x),\ldots,z^{\prime p}(x))\quad\text{on } V,
\]
where $\ell\in H^0(V,\OO_V^\times)$.
Differentiating on $V$ and dividing by $\ell$, we obtain
\begin{equation}\label{eq:positive-cocycle}
 \frac{1}{\ell}A(0,dz^1,\ldots,dz^p)
 =(1,z^{\prime 1},\ldots,z^{\prime p})\,d\log\ell+(0,dz^{\prime 1},\ldots,dz^{\prime p})\quad\text{on } V.
\end{equation}
By taking determinants and logarithmic differentials, we obtain
\begin{equation}
  \label{eq:l-f}
 d\log\ell=-\frac{1}{p+1}d\log\det df\quad\text{on } V.
\end{equation}
For a local section $u$ of $\cE_+|_V$, we have $u(dw^j)=0$, so 
\begin{equation}\label{eq:euler-transition}
\begin{aligned}
 u(\sigma_2)-u(\sigma_1)
 \underalign{\eqref{eq:positive-splitting}}{=}
 -\frac{1}{p+1}u(d\log\det df)
 \underalign{\eqref{eq:l-f}}{=}
 u(d\log\ell)
\end{aligned}
\end{equation}
and  $u(dz^{\prime j})=u\bigl(d(f^j\circ z)\bigr)$ for any $j=1, \ldots, p$. 
Hence
\[
\begin{aligned}
 \Phi_2(u)
 &\underalign{\eqref{eq:euler-transition}}{=}
 u(\sigma_1)(1,z')+
 \underbrace{u(d\log\ell)(1,z')+(0,u(dz^{\prime 1}),\ldots,u(dz^{\prime p}))}
 _{=\ell^{-1}A(0,u(dz^1),\ldots,u(dz^p))\ \text{by }\eqref{eq:positive-cocycle}}
 \underalign{A(1,z)=\ell(1,z')}{=}
 \ell^{-1}A\Phi_1(u).
\end{aligned}
\]
In particular, we have
\(\Phi_2(x)\circ\Phi_1(x)^{-1}=\ell(x)^{-1} A\), proving (2).
\end{proof}

\subsubsection{The negative factor}\label{sec:negative}
In this subsubsection, we assume that $q>0$.
\begin{prop}\label{prop:negative}
Let $\cE_- \coloneqq\cF_-^\vee\oplus\OO_X$ be the reflexive sheaf of rank $q+1$ on $X$.
Then $\cE_-$ admits a Higgs field $\theta_-$ 
such that the Higgs bundle $(\SheafEnd(\cE_-)|_{X_{\reg}},\ad\theta_-)$ admits a harmonic metric.
\end{prop}
Here $\ad\theta_-$ is the holomorphic morphism on $X_{\reg}$ defined by
\[
\ad\theta_-\colon \SheafEnd(\cE_-)|_{X_{\reg}} \longrightarrow \SheafEnd(\cE_-)|_{X_{\reg}}\otimes\Omega_{X_{\reg}}^1, \quad B\longmapsto \theta_-\circ B-(B\otimes\id_{\Omega_{X_{\reg}}^1})\circ\theta_-.
\]
Notice that $(\ad\theta_-)\wedge(\ad\theta_-)=0$ follows from $\theta_-\wedge\theta_-=0$. That is,  $\ad\theta_-$ is a Higgs field.

\begin{proof}
Let $\iota\colon\cF_-^\vee\hookrightarrow\Omega_X^{[1]}$ be the dual of the projection $\cT_X\to\cF_-$.
As in \cite[Proposition~2.8]{IMM24} (see also\ \cite[Examples~5.3--5.4]{GKPT19b}), we define
\begin{equation}\label{eq:negative-theta}
 \theta_-\colon \cE_-\longrightarrow \cE_-\otimes\Omega_X^{[1]},
 \qquad (\alpha,t)\longmapsto (0,1)\otimes\iota(\alpha).
\end{equation}
Since $\theta_-\wedge\theta_-=0$, 
$(\cE_-,\theta_-)$ is a reflexive Higgs sheaf of rank $q+1$.

We define a Hermitian metric $h$ on $\cE_-|_{X_{\reg}}=F_-^\vee\oplus\OO_{X_{\reg}}$ by
\[
 |(\alpha,t)|_h^2=|\alpha|_{(g|_{F_-})^\vee}^2+\frac{c}{2}|t|^2.
\]
We show that the connection $\nabla=D_h+\theta_-+\theta_-^{*h}$ is projectively flat.
Since the projection $T_{X_{\reg}}\to F_-$ is parallel by Subsubsection~\ref{sec:splitting}, so are $\theta_-$ and $\theta_-^{*h}$. Hence
\[
 F_\nabla
 \underalign{\text{(by $\theta_-\wedge\theta_-=0$)}}{=}
 F_h+
 \underbrace{d_{D_h}\theta_-+d_{D_h}\theta_-^{*h}}
 _{=0\ \text{by parallelism}}
 +[\theta_-,\theta_-^{*h}]
 =F_h+[\theta_-,\theta_-^{*h}].
\]
To prove projective flatness, it is enough to show that $F_\nabla(v,\bar w)\in\C\,\id$ for all $v,w\in T_xX_{\reg}$ and $x\in X_{\reg}$. 
By the local product structure and \eqref{eq:negative-theta}, $F_\nabla(v,\bar w)=0$ if either vector lies in $(F_+)_x$.
Thus it suffices to show that $F_\nabla(e_i,\bar e_j)$ is scalar for all $i,j$, where $e_1,\ldots,e_q$ is a unitary basis of $(F_-)_x$.
Let $e^1,\ldots,e^q$ be the dual basis and take $(\alpha,t)\in(F_-)_x^\vee\oplus\C$.
Then
\[
\begin{aligned}
 F_\nabla(e_i,\bar e_j)(\alpha,t)
 &\underalign{\text{\S\ref{sec:curvature}},\,\eqref{eq:negative-theta}}{=}\qquad
 \underbrace{\frac{c}{2}\bigl(\delta_{ij}\alpha+\alpha(e_i)e^j,0\bigr)}
 _{=F_h(e_i,\bar e_j)(\alpha,t)}
 +\underbrace{\frac{c}{2}\bigl(-\alpha(e_i)e^j,t e^j(e_i)\bigr)}
 _{=[\theta_-,\theta_-^{*h}](e_i,\bar e_j)(\alpha,t)}
 \underalign{\text{\raisebox{-2.8ex}{(by $e^j(e_i)=\delta_{ij}$)}}}{=}\qquad
 \frac{c}{2}\delta_{ij}(\alpha,t).
\end{aligned}
\]
Thus $F_\nabla(e_i,\bar e_j)=\frac{c}{2}\delta_{ij}\id$, and hence $\nabla$ is projectively flat.
It follows that the induced metric on $\SheafEnd(\cE_-)|_{X_{\reg}}$ is harmonic.
\end{proof}

\subsubsection{Completion of the proof of smoothness of $Y$}\label{sec:proof}

Assume that $c>0$.
It remains to show that $Y$ is smooth.
By Propositions~\ref{prop:positive} (2) and~\ref{prop:negative}, the Higgs bundle
\[
 \bigl(\SheafEnd(\cE_+)|_{X_{\reg}},0\bigr)\oplus
 \bigl(\SheafEnd(\cE_-)|_{X_{\reg}},\ad\theta_-\bigr)
\]
admits a harmonic metric. (Note that a unitary flat metric is harmonic for the zero Higgs field.)
The sheaf $\SheafEnd(\cE_+)\oplus\SheafEnd(\cE_-)$ is reflexive.
Thus Proposition~\ref{prop:tpi-extension} implies that
\[
 \gamma^{[*]}\bigl(\SheafEnd(\cE_+)\oplus\SheafEnd(\cE_-)\bigr)
\]
is locally free on $Y$.
By Propositions~\ref{prop:positive} and~\ref{prop:negative}, 
$\gamma^{[*]}\cT_X=\gamma^{[*]}(\cF_+\oplus\cF_-)$
is locally a direct summand of 
$ \gamma^{[*]}\bigl(\SheafEnd(\cE_+)\oplus\SheafEnd(\cE_-)\bigr)$. 
Thus $\cT_Y\simeq\gamma^{[*]}\cT_X$ is locally free.
Since $Y$ is klt, the Lipman--Zariski theorem (\cite[Theorem~6.1]{GKKP11}, \cite[Theorem~1.13]{KS21}) implies that $Y$ is smooth.\qed

\subsection{Extension of the metric and end of the proof of Theorem~\ref{thm:main}}\label{sec:extension}
\label{sec:removal}

Set $S\coloneqq\gamma^{-1}(X_{\sing})$.
Since $X$ is normal and $\gamma$ is finite, $\codim_Y S\geq 2$.
By purity, $\gamma$ is \'etale over $X_{\reg}$.
Thus $(Y\setminus S,\gamma^*g)$ is locally holomorphically isometric to the model $(N,g_N)$ fixed in Subsubsection~\ref{sec:flat}.
Fix $a\in S$ and take a coordinate ball $a\in B\subset Y$.
To extend $\gamma^*g$ to $B$, it suffices to find a local biholomorphism $\overline F\colon B\to N$ such that $\overline F^*g_N=\gamma^*g$ on $B\setminus S$.

Let $\{U_i\}$ be an open covering of $B\setminus S$ with holomorphic isometries $\varphi_i\colon U_i\to N$ onto open subsets of $N$.
By \eqref{eq:models}, for each connected component $V$ of $U_i\cap U_j$, the change of coordinates
$\varphi_j\circ\varphi_i^{-1}\colon\varphi_i(V)\to\varphi_j(V)$ extends to a global holomorphic isometry of $N$.
Let $\pi\colon(B\setminus S)_{\univ}\to B\setminus S$ be the universal cover.
As in \cite[Section~3.5]{Thu80}, analytic continuation along paths gives a developing map
\[
 \operatorname{dev}\colon(B\setminus S)_{\univ}\longrightarrow N,\qquad
 \operatorname{dev}^*g_N=\pi^*(\gamma^*g|_{B\setminus S}).
\]
Since $\codim_Y S\geq 2$, the inclusion $B\setminus S\hookrightarrow B$ induces an isomorphism $\pi_1(B\setminus S)\simeq\pi_1(B)=1$.
Hence $\pi$ is an isomorphism, and $F\coloneqq\operatorname{dev}\circ\pi^{-1}\colon B\setminus S\to N$ is a local biholomorphism satisfying $F^*g_N=\gamma^*g|_{B\setminus S}$.

The model $N$ is a homogeneous K\"ahler manifold and is disk-convex by the maximum principle.
By Hartogs' theorem, the envelope of holomorphy of $B\setminus S$ is $B$.
Hence \cite[Theorem~6 and Remark~8]{Iva08} implies that $F$ extends to a local biholomorphism $\overline F\colon B\to N$.
Thus $\gamma^*g$ extends to a smooth Bochner-flat K\"ahler metric $\overline g$ on $Y$.
The extension is unique since $Y\setminus S$ is dense in $Y$, and $\overline g$ is complete since $Y$ is compact.

\begin{proof}[Completion of the proof of Theorem~\ref{thm:main}]
Since $Y$ is smooth by Subsection~\ref{sec:smoothness} and the extension $\overline g$ of $\gamma^*g$ is Bochner-flat, 
Theorem~\ref{thm:kamishima-bryant} implies that $(Y_{\univ},\pi^*\overline\omega)$ is holomorphically isometric to one of the models in \eqref{eq:universal-cover}.
\end{proof}

\section{Proof of Corollaries~\ref{cor:space-forms} and~\ref{cor:reverse-my}}
\label{sec:cover}
\subsection{Proof of Corollary~\ref{cor:space-forms}}
By Subsection~\ref{sec:curvature}, $g$ is Bochner-flat and has constant scalar curvature.
The assertion follows from Theorem~\ref{thm:main}, using the compactness of $\C \PP^n$ when $c>0$ and Bieberbach's theorem when $c=0$.\qed

\subsection{Proof of Corollary~\ref{cor:reverse-my}}\label{sec:reverse-my}
Let $\gamma\colon Y\to X$ and $\overline g$ be as in Theorem~\ref{thm:main}.
Let $\alpha$ be a K\"ahler class on $X$.
By \cite[Proposition~3.6]{GK20}, $\gamma^*\alpha$ is a K\"ahler class on $Y$.
Choose a K\"ahler form $\eta\in\gamma^*\alpha$ on $Y$.
Since $\cT_Y\simeq\gamma^{[*]}\cT_X$ by \eqref{eq:tangent-pullback}, we have
\begin{equation}
\begin{aligned}
\label{eq:identity-chern}
 &\deg(\gamma)\bigl(2(n+1)\hc_2(X)-n\hc_1(X)^2\bigr)\cdot \alpha^{n-2}
 \underalign{\text{\cite[Proposition~5.6]{GK20}}}{=}\qquad
 \bigl(2(n+1)c_2(Y)-nc_1(Y)^2\bigr)\cdot(\gamma^*\alpha)^{n-2}\\
 &\qquad\underalign{\text{Chern--Weil \& \eqref{eq:tangent-pullback}}}{=}\qquad
 \int_Y\bigl(2(n+1)c_2(T_Y,\overline g)-nc_1(T_Y,\overline g)^2\bigr)\wedge\eta^{n-2}.
\end{aligned}
\end{equation}

Let $M$ be an $r$-dimensional complex manifold and let $h$ be a K\"ahler metric of constant holomorphic sectional curvature on $M$. Then the Chern forms of $h$ satisfy
\begin{equation}\label{eq:chern-space-form}
 2(r+1)c_2(T_M,h)
 \underalign{\text{\cite[proof of Theorem~1]{CO75}}}{=}
 r c_1(T_M,h)^2.
\end{equation}
Thus, if $Y_{\univ}\simeq\C^n$, $\C \PP^n$, or $\BB^n$, then the value of $\eqref{eq:identity-chern}$ is zero.
We treat the case when $(Y_{\univ},\pi^*\overline\omega)\simeq(\C \PP^p\times\BB^q,\omega_c^p\oplus\omega_{-c}^q)$ with $p,q,c>0$ and $p+q=n$.
Applying \eqref{eq:chern-space-form}, we obtain
\[
\begin{aligned}
 &\bigl(2(n+1)c_2(T_Y,\overline g)-nc_1(T_Y,\overline g)^2\bigr)\wedge\eta^{n-2}\\
 &\underalign{\eqref{eq:chern-space-form}}{=}
 (n+1)\underbrace{\Bigl(
 \tfrac{p}{p+1}\Ric(\omega_c^p)^2
 +\tfrac{q}{q+1}\Ric(\omega_{-c}^q)^2
 +2\Ric(\omega_c^p)\wedge\Ric(\omega_{-c}^q)
 \Bigr)}_{2c_2(T_Y,\overline g)}\wedge\eta^{n-2}\\
 &\qquad \underalign{}{-} n\underbrace{\bigl(\Ric(\omega_c^p)+\Ric(\omega_{-c}^q)\bigr)^2}_{c_1(T_Y,\overline g)^2}\wedge\eta^{n-2}\\
 &\underalign{n=p+q}{=}
 -\frac{q}{p+1}\underbrace{\Ric(\omega_c^p)^2\wedge\eta^{n-2}}_{\geq 0}
 -\frac{p}{q+1}\underbrace{\Ric(\omega_{-c}^q)^2\wedge\eta^{n-2}}_{\geq 0}
+2\underbrace{\Ric(\omega_c^p)\wedge\Ric(\omega_{-c}^q)\wedge\eta^{n-2}}_{<0}.
\end{aligned}
\]
Thus the value of $\eqref{eq:identity-chern}$ is strictly negative. 
Hence the inequality \eqref{eq:reverse-my} holds with equality precisely when $Y_{\univ}\simeq\C^n$, $\C \PP^n$, or $\BB^n$, that is, when $g$ has constant holomorphic sectional curvature.\qed

\subsection{Remarks on the constant scalar curvature assumption}\label{sec:examples}

If $X$ is smooth, then we can drop the constant scalar curvature assumption in Theorem~\ref{thm:main}. 
But when $X$ is not smooth, we need this assumption.
\begin{ex}\label{ex:weighted}
 Consider the weighted projective plane $X=\PP(1,1,2)$. $X$ has an $A_1$ singularity only at $[0:0:1]$.
 Since the homotopy $[x:y:z]\mapsto[x:y:(1-t)z]$ (for $0\leq t\leq 1$) gives a deformation retraction of $X_{\reg}$ onto $\{z=0\}\simeq\C \PP^1$, we have $\pi_1(X_{\reg})=1$, and finally 
$X$ admits no finite quasi-\'etale cover by a smooth variety.

$X_{\reg}$ also admits a Bochner-flat K\"ahler metric $g$.
Indeed, by \cite[Theorem~11]{Bry01}, $X$ admits a Bochner-flat orbifold K\"ahler metric $g_\orb$. 
Since $X$ has a singularity only at $[0:0:1]$, 
the restriction $g$ of $g_\orb$ to $X_{\reg}$ 
is a Bochner-flat K\"ahler metric.

If $g$ had constant scalar curvature, Theorem~\ref{thm:main} and $\pi_1(X_{\reg})=1$ would imply $X\simeq\C \PP^2$, a contradiction.
In fact, the explicit formulas in \cite[(3.13)--(3.14)]{Via13} show that the scalar curvature of $g$ is nonconstant
(see also \cite[Theorem~1.2]{Via13}).
\end{ex}

\section*{AI Disclosure}

The author used the
\href{https://github.com/frenzymath/Rethlas}{Rethlas system}~\cite{Ju+26}
and the \href{https://github.com/frenzymath/Pharos}{Pharos system},
both developed by the FrenzyMath team. 
He also used the Riefe-Folio system developed by himself.
The models used included OpenAI's GPT-6.1--6.3 Astra
and GPT-6.2 Sol.

In September and October 2026, the author used the Rethlas
system to explore possible approaches.
In December 2026, he used the Pharos system to prepare an
earlier version of the manuscript and to examine the
mathematical arguments and calculations.
He subsequently used the Riefe-Folio system to proofread
the manuscript and improve the consistency of the notation
and terminology.

The author had no confidence in the arguments generated by AI.
Thus he reviewed the entire manuscript in detail,
checked the arguments himself, and rewrote many of them, with a lot of help from GPT-6.3 Astra.
In preparing the final manuscript, the author reorganized
the arguments and refined the mathematical exposition.
The author takes full responsibility for the results and
proofs in this paper and for citing previous work accurately
and fully.

\bibliographystyle{alpha}
\bibliography{klt_kamishima_bryant.bib}
\end{document}